%% file: main.tex
\documentclass[11pt,a4paper]{article}
\usepackage[T1]{fontenc}
\usepackage{lmodern}
\usepackage{amsmath,amssymb}
\usepackage{booktabs}
\usepackage{tikz}
\usepackage[margin=2.6cm]{geometry}
\usepackage[round]{natbib}
\usepackage[hidelinks,pdfauthor={Matteo Fischetti},pdftitle={Beyond presolve: recognizing and reformulating location, packing and trim loss models}]{hyperref}

\newtheorem{proposition}{Proposition}
\newenvironment{proof}{\par\smallskip\noindent\textit{Proof.}\ }{\hfill$\Box$\par\medskip}
\newcommand{\code}[1]{\texttt{#1}}
\AtBeginDocument{\emergencystretch=2em\tabcolsep=4.5pt}
\input{results.tex}
\newcommand{\sieve}{MIP-Sieve}
\newcommand{\nolinks}{\textnormal{\textsc{Drop}}}
\newcommand{\proj}{\textnormal{\textsc{Project}}}
\title{Beyond presolve: recognizing and reformulating\\location, packing and trim loss models}
\author{Matteo Fischetti\thanks{Department of Information Engineering (DEI), University of Padova, Via Gradenigo 6/A, 35131 Padova, Italy. \href{mailto:matteo.fischetti@unipd.it}{\texttt{matteo.fischetti@unipd.it}}}}
\date{}

\AddToHook{env/table/begin}{\setlength{\belowcaptionskip}{4pt}}
\begin{document}
\maketitle

\begin{abstract}
A mixed-integer model can be correct and still be written in a form that a solver handles slowly. Can a computer infer from the input model alone that the same decisions have a better formulation, and make the change? In this paper we investigate a preprocessing step that replaces a whole block of the model with a different, hopefully better, formulation. Solutions are recovered in the original variables, without solver callbacks. When a suitable structure is present, a change usually left to the modeler can thus be automatic, and the computing time can fall by more than ten times. Our main case study is facility location with separable quadratic allocation costs, possibly with additional constraints. We group the allocations of a customer that the constraints do not distinguish, keep only their total, characterize when this projection weakens the relaxation, and give a sharp bound on the loss in the cost of a group. Projection greatly reduces the computing time of a state-of-the-art general-purpose mixed-integer solver (Gurobi) on the well-known K\"orkel--Ghosh instances. The gain is smaller on other families and, in our tests, fades as the side constraints distinguish more groups of allocations per customer. In bin packing, an arc-flow model, within our size limits, solves more runs to optimality than the original assignment model. In conic trim loss with Gurobi, most of the gain comes from exposing the hidden products. The structures we recognize are rare in general-purpose public libraries, and we claim no speedup on general models.
\end{abstract}


\section{Introduction}\label{sec:intro}

Before the search starts, a mixed-integer programming (MIP) solver presolves the model. The routines tighten bounds, fix variables, remove redundant rows and dominated columns, and improve coefficients. They have a long history in linear programming \citep{BrearleyMitraWilliams75,AndersenAndersen95} and in 0--1 and mixed-integer programming \citep{CrowderJohnsonPadberg83,Savelsbergh94}. \citet{AchterbergEtAl20} describe presolve as techniques that reduce the size of a formulation and, more importantly, improve its strength.

Most classical reductions look at a few rows and columns at a time. Modern presolve goes further: it substitutes and aggregates variables, merges parallel columns and exploits special structures, and a postsolve step maps the solution back to the original variables \citep{GleixnerGottwaldHoen23}. The difference from our approach is therefore one of degree. We ask what a whole block of the model represents, and we replace it by another formulation of the same decisions, with an explicit recovery of the original solution. The replacement may add new variables, make the model larger or even weaken its continuous relaxation. It may then fail the usual test for a presolve reduction and still pay off. The choice of a formulation is normally left to the modeler, who knows what the variables mean. In our setting, instead, the input consists only of the objective, the linear constraints, the cones, and the types and bounds of the variables, with no names and no annotations. We use \emph{beyond presolve} to refer to this change of formulation.

There is precedent for automating such choices. \citet{VanRoyWolsey87} used the term automatic reformulation for a system that adds strong valid inequalities to a mixed 0--1 program as cutting planes, and \citet{LibertiCafieriTarissan09} survey reformulations obtained by symbolic transformations of a model. \citet{BergnerEtAl15} detect a block structure to obtain a Dantzig--Wolfe reformulation, while \citet{BonamiEtAl20} automate Benders decomposition within a MIP solver. \citet{KhaniyevElhedhliErenay18} look for block structures by community detection, and \citet{Salvagnin16} recovers groups of variables with the same meaning from a flat model. Other authors look for structures that have a name, such as pooling problems in a mixed-integer nonlinear model \citep{CecconEtAl16}, permutation structures in a MIP \citep{Salvagnin14} or global constraints in a constraint model \citep{LeoEtAl22}. Very recently, \citet{DekkerEtAl26} used large language models to devise rules that recover global constraints from MIPLIB files, with a formal proof of each rule.

For convex nonlinear models, \citet{SharmaMahajan22} detect on--off structures to strengthen the relaxation by means of perspectives (convex constraints that tighten the relaxation of a nonlinear cost paid only when a binary variable is one; see Section~\ref{sec:fl}), and \citet{BestuzhevaGleixnerVigerske23} study the corresponding cuts within a branch-and-cut solver for general nonlinear models. \citet{BestuzhevaGleixnerAchterberg25} detect bilinear products implied by the linear constraints of a MIP, and use them to separate cuts. In our facility location models the input already contains the perspectives. We ask which of them can be eliminated together, even at the expense of a weaker relaxation. In bin packing and in trim loss we construct an explicit network or a linear model, solved without a pricing routine.

For each replacement we have to establish two facts. Every feasible solution of the input must have a counterpart in the new formulation of no greater cost. Conversely, from any feasible solution of the new formulation we must be able to recover one in the original variables of no greater cost. For minimization this preserves feasibility and the optimal value. It allows us, for instance, to change which bin receives an item, provided that we also satisfy any restrictions the modeler placed on the bin labels.

A natural setting for procedures of this kind is the MIP-Sieve software, which tries a list of reformulations on the input model and uses the first one that applies. An unpublished technical report~\citep{SievePreprint} serves as the technical documentation of this software project, hosted on GitHub. The report contains a first version of the three reformulations studied here and the equivalence result for trim loss. The analysis of the loss in the relaxation for location, the side constraints, the additional instances and most of the computational controls are new.

\subsection{Three applications}

Our main case study is separable quadratic facility location (Section~\ref{sec:fl}). \citet[Corollary~2.1]{GunlukLeeWeismantel07} give the least cost of serving a customer from a given set of open facilities. \citet{FischettiLjubicSinnl17} use this calculation in a Benders decomposition code dedicated to this problem, and \citet{YangEtAl26} propose Benders cuts based on perspective functions for a broader class of allocation costs. A dedicated code is the natural reference for the plain problem. We ask instead what can be achieved by changing the formulation alone, for a model whose structure is not declared and with the solver used as it is. We use the calculation to eliminate allocations within groups, leaving the amount served by each group to the solver. A group consists of allocations of one customer that have the same coefficient in every linear constraint, apart from the link of each allocation to its own facility. We show exactly when the substitution reduces the allocation cost at fractional values of the opening variables. We then measure what we gain by eliminating the allocations, using as a control a formulation that keeps them and reproduces the same relaxation value.

Projection has been used on related models with a different aim. \citet{FrangioniEtAl11} project the integer variables out of the perspective relaxation and obtain a piecewise-quadratic program. \citet{AtamturkGomez23} project out the continuous variables of a rank-one quadratic function with indicators. We eliminate continuous variables too, but we keep the binary variables that open the facilities, and write one cone for each group in place of one for each allocation.

Aggregation is also a way to deal with symmetry. Orbital shrinking \citep{FischettiLibertiEtAl17} replaces each orbit of symmetric variables by its sum. \citet{KnuevenEtAl18} aggregate identical generators in unit commitment, \citet{WuEtAl26} combine aggregation with the perspective for units with the same cost and constraints, and \citet{QuEtAl26} study aggregation in separable quadratic problems with symmetric structures. Our groups are not orbits of the model, in general. Their columns are interchangeable in the constraints that remain once the links and the cones are set aside, but each allocation refers to its own facility and may have its own cost. The best split is then no longer the even one, as with symmetric variables in a convex model, but gives each open facility a share inversely proportional to its cost. Moreover, each facility keeps its own opening variable. The price is a relaxation that may become weaker, and we bound the loss in the cost of a group.

Two further structures test the same idea. In bin packing (Section~\ref{sec:bpp}) an assignment model tells us where to put each item, whereas a path in the arc-flow model of \citet{ValerioDeCarvalho99} describes the contents of a single bin. We show how to recover the latter representation even when the former contains constraints or variable fixings intended to break symmetry. Before changing the formulation, our procedure runs a heuristic search for a packing. Since this search can already provide a good starting solution, we compare changing the formulation with giving this solution to the solver. In cutting a paper roll (Section~\ref{sec:tls}), the number of pieces of a given width is the product of two decisions, how many to cut in a pattern and how often to use it. The conic input no longer contains these products explicitly. We recover them from the cones and the demand constraints, and linearize them by a special case of inductive linearization \citep{Mallach21}. Here we can test how much of the gain survives if we stop as soon as the products are visible.

The present paper is organized as follows. In Section~\ref{sec:fl} we address separable quadratic facility location. We first define the groups of allocations and their projection, then bound the resulting loss in the relaxation, and finally report our experiments, also with side constraints. Section~\ref{sec:bpp} is devoted to bin packing and Section~\ref{sec:tls} to trim loss. In Section~\ref{sec:end} we discuss how often our tests succeed on general-purpose libraries, and draw some conclusions. Numerical tests, further results and some proofs are given in the appendices.

\subsection{Computational setup}

The input is retained for solution checking and for use when a replacement would be too large. The tests only read the model: no linear relaxation is solved to decide whether to make a replacement. We study each procedure on the formulations it is designed for. The tests are deliberately specific, and on general-purpose public libraries such as MIPLIB and CBLIB they rarely succeed: Section~\ref{sec:end} gives the figures. Our computational question is what one gains when a test succeeds.

Our computations normally start from an input model in memory. We charge the time for the test of the relevant structure, construction of the replacement, optimization, recovery and checking, for the relevant procedure alone (on each class of models we run only the test for its own structure, not all three), and exclude reading or generating the common input. In a separate experiment with Xpress and SCIP (Table~\ref{tab:port}), we build the location formulations directly from the same cost data. Once we choose a formulation, we use the solver's own presolve and search. No callback supplies a cut, a branching decision or a solution during the search.

Unless otherwise specified we use Gurobi 14.0.0 \citep{Gurobi} with one thread, a limit of 300 seconds and random seeds 0, 1 and 2. The other solvers are Xpress 10.0.0, SCIP 10.0.2 \citep{HojnyEtAl25} and HiGHS 1.16.1 \citep{HuangfuHall18}. A \emph{run} is one input formulation with one random seed for a given method. We count a run as \emph{closed} if we accept an optimality claim within the budget, including the case of a packing whose number of bins equals a combinatorial lower bound that we compute before calling the solver (Section~\ref{sec:bpp}). We check the recovered solution in the input model. The numerical tests are in Appendix~\ref{app:loc} for location, in Appendix~\ref{app:bpp} for bin packing and in Appendix~\ref{app:tls} for trim loss. A feasible solution alone cannot certify a floating-point lower bound.

In the tables, $N$ denotes the number of closed runs. Time $T$ in seconds is the geometric mean after adding one second to each time and subtracting one from the mean, i.e., the usual shifted geometric mean, which limits the weight of very short runs. Every run without an accepted closure costs 300 seconds, even if it ended early, so that no method is rewarded for stopping without a verified optimum. We use paired counts to indicate where a difference comes from: for two methods on the same runs, we count the runs closed by one and not by the other. Formulations of the same data and repetitions with different seeds are dependent observations. Symbols are local to each of the next three sections.

\section{Separable quadratic facility location}\label{sec:fl}
\subsection{Identifying groups of allocations}\label{sec:groups}

The data are $n\ge1$ facilities, for the moment without capacities, and $m\ge1$ customers with unit demand. Facility $i$ is open if $y_i=1$, at a fixed cost $f_i$. If it supplies a fraction $x_{ij}$ of the demand of customer $j$, we pay $c_{ij}x_{ij}^2$, where $c_{ij}\ge0$. The quadratic costs are thus separable, in contrast to the quadratic $p$-median problem~\citep{YangBuiLoxton25}, where the quadratic terms are products of two opening variables. The natural formulation minimizes $\sum_if_iy_i+\sum_{i,j}c_{ij}x_{ij}^2$ subject to the demand constraints and to the links $x_{ij}\le y_i$. As in a big-M model, its continuous relaxation is weak: at a fractional $y_i$ it charges $c_{ij}x_{ij}^2$, as if the facility were fully open. A fractional $y_i$ is better read as a mixture of a closed facility and of an open one that supplies $x_{ij}/y_i$, at a cost of $y_i\,c_{ij}(x_{ij}/y_i)^2=c_{ij}x_{ij}^2/y_i$. The \emph{perspective reformulation} \citep{FrangioniGentile06,GunlukLinderoth10} charges this larger value, and no convex relaxation of a single allocation with its opening variable can charge more. To write it, we let a variable $z_{ij}$ take the place of $x_{ij}^2$ in the objective, and require $x_{ij}^2\le z_{ij}y_i$. A constraint of the form $a^2\le bc$, written for variables $a$, $b$, $c$ with $b,c\ge0$, is convex and is called a rotated second-order cone; state-of-the-art MIP solvers accept it and handle it by a barrier algorithm or by linear cuts. The model reads
\begin{align}
 \min\ & \sum_{i=1}^{n}f_iy_i+\sum_{i=1}^{n}\sum_{j=1}^{m}c_{ij}z_{ij} \label{fl:obj}\\
 & \sum_{i=1}^{n}x_{ij}=1, && j=1,\dots,m, \label{fl:dem}\\
 & x_{ij}\le y_i, && i=1,\dots,n,\ j=1,\dots,m, \label{fl:link}\\
 & x_{ij}^2\le z_{ij}\,y_i, && i=1,\dots,n,\ j=1,\dots,m, \label{fl:cone}\\
 & y_i\in\{0,1\},\quad 0\le x_{ij}\le1,\quad z_{ij}\ge0, && i=1,\dots,n,\ j=1,\dots,m. \label{fl:dom}
\end{align}
This is a mixed-integer quadratically constrained program with $n+2nm$ variables and $nm$ cones~\eqref{fl:cone}. Only the variables $y_i$ are integer. The allocations $x_{ij}$ are continuous, so the demand of a customer can be split among several open facilities. With $y_i=0$ the cone leaves no choice but $x_{ij}=0$. With $y_i=1$ it reads $z_{ij}\ge x_{ij}^2$, and we lose nothing by taking $z_{ij}=x_{ij}^2$. For $0<y_i<1$ it yields $z_{ij}\ge x_{ij}^2/y_i$, the cost of the mixture described above (in the literature, the perspective of the square), which is a stronger bound than $z_{ij}\ge x_{ij}^2$ whenever $x_{ij}>0$.

For an integer opening vector $y$, constraint~\eqref{fl:link} is redundant in this formulation. If $y_i=0$, the cone already forces $x_{ij}=0$. If $y_i=1$, the demand constraint and nonnegativity give $x_{ij}\le1$. For a fractional $y$, however, the constraint is not redundant.

We will group allocations of the same customer to different facilities. The idea behind our procedure is to identify groups of $x$ variables that can be replaced by their sum without loss of optimality when the opening variables $y_i$ are integer, although the continuous relaxation may become weaker. This is in the spirit of orbital shrinking \citep{FischettiLibertiEtAl17}, where each group is an orbit of symmetric variables. Symmetry, however, is not our only weapon here. Two allocations may refer to different facilities and have different costs, and it may still be possible to replace them by their sum.

To see when this is possible, consider a single customer $j$. Suppose that $p\ge1$ out of $n=4$ facilities are open and that $c_{ij}=1$ for every $i$. By symmetry and convexity, the cheapest way to satisfy~\eqref{fl:dem} is to split the unit demand evenly among the open facilities, with $x_{ij}=1/p$ for each of them and a total cost of $p\,(1/p)^2=1/p$. With equal unit costs, the number $p$ of open facilities is thus all we need to compute this value, and no allocation has to be kept. Now let $p=4$ and suppose that the input model contains the additional constraint $x_{1j}+x_{2j}\ge3/4$. The even split is no longer allowed. Yet this constraint only needs to know the sum $u_1=x_{1j}+x_{2j}$. Let $u_2=x_{3j}+x_{4j}=1-u_1$ be the rest of the demand. For given values of the two sums, the cheapest split costs
\[
             \frac{u_1^2}{2}+\frac{u_2^2}{2}.
\]
The minimum over $u_1\ge3/4$ is $5/16$, attained at $u_1=3/4$. The additional constraint requires us to distinguish facilities 1 and 2 from facilities 3 and 4, but not the two facilities within each pair. This suggests the rule we follow. We keep only the distinctions that the remaining constraints require, and recover the individual allocations after optimization. In the matrix of the linear constraints, the columns of $x_{1j}$ and $x_{2j}$ differ in the links~\eqref{fl:link}, because each allocation is linked to its own facility. Once each allocation's own link is set aside, the two columns agree in every remaining row. The same holds for $x_{3j}$ and $x_{4j}$. This gives us a way to find the pairs even if the input says nothing about facilities or customers. The unit costs within a pair may differ, and the opening variables $y_i$ need not be fixed in advance.

We allow extra linear constraints, possibly involving the allocations. For a fixed customer $j$, a group $G_j$ is a set of facilities $i$ whose allocations $x_{ij}$ we replace by their sum. A customer may have several groups, which must be disjoint, and $G_j$ denotes any one of them. Groups of different customers may instead share facilities, so the same opening variable may occur in many groups. The following checks apply to every $i\in G_j$.
\begin{itemize}
\item $x_{ij}$ is continuous, has lower bound zero, upper bound at least one and zero linear cost. It belongs to a unit demand equality whose variables are all nonnegative and have coefficient one. We identify its link to a binary $y_i$ and its cone~\eqref{fl:cone} with the same $y_i$.
\item The continuous $z_{ij}$ has lower bound zero, no upper bound and objective coefficient $c_{ij}\ge0$. It occurs in no other constraint. Neither $x_{ij}$ nor $z_{ij}$ occurs in any other nonlinear expression, including the objective. We require the displayed unit coefficients. For instance, $x_{ij}^2\le2z_{ij} y_i$ would require rescaling the cost.
\item In the matrix of the linear constraints, the columns of the $x_{ij}$ in the group coincide once the entry of each allocation's own link is deleted. The comparison covers all the other linear constraints, including any additional ones, and we retain all of them.
\end{itemize}
The test also checks the rest of the model, and declines it unless every other constraint is linear or a cone of the form~\eqref{fl:cone} with a binary $y_i$. The test compares coefficients as they are written. It does not recognize a link, a demand constraint or a cone that has been multiplied by a constant or reversed in sign, although the model is the same. We use groups of size at least two, and keep any other allocation as it is. To see the role of the bound test, take two open facilities with unit costs. A separate upper bound $x_{1j}\le1/4$ raises the cost of serving a full unit from $1/2$ to $5/8$, although the two columns may still coincide.

To find the groups, store the matrix of the linear constraints by columns, each as a list of row indices and coefficients. For each allocation that passes the first two checks, remove its own link from its list and use the demand constraint and the remaining list as a key. Check equality of the lists before merging, and require distinct opening variables $y_i$ in each group: if two allocations with the same key refer to the same facility, we leave all the allocations with that key as they are. Suppose the test examines $L$ nonzero entries of the constraint matrix, with each column already in row order. For a given identification of demand constraints, links and cones, the grouping can be implemented in $O(L\log L)$ time and $O(L)$ space by sorting the entries and assigning integer identifiers to equal lists, starting from their last entries. Each pair consisting of one entry and the identifier of its suffix, i.e., of the part of the list that follows it, is processed once. This bound is for grouping once the constraints have been identified. It excludes extracting the model from a solver. Recovery takes linear time in the number of selected allocations.

\subsection{Replacing a group by its sum}

The test returns a list of groups. For the $k$-th group in the list, say $G_j$ for some customer $j$, we define a variable $u_k=\sum_{i\in G_j}x_{ij}$ that replaces the variables $x_{ij}$ in the sum. Its coefficient in every retained constraint is the common coefficient of these variables. We impose
\begin{equation}\label{eq:domain}
   0\le u_k\le1,\qquad u_k\le\sum_{i\in G_j} y_i .
\end{equation}
The first upper bound follows from the unit demand constraint. The second keeps track of whether the group can serve any demand at all. If the group contains every variable of the customer's demand constraint, we set $u_k=1$.

Let $P_k$ and $Z_k$ be the subsets of $G_j$ with positive and zero unit cost, respectively. If $P_k$ is empty, \eqref{eq:domain} suffices and the group costs nothing. Otherwise set $b_k=\min_{i\in P_k} c_{ij}$ and use
\begin{equation}\label{eq:cost}
 s_k=\sum_{i\in P_k}\frac{b_k}{c_{ij}}y_i,\qquad
 r_k\ge u_k-\sum_{i\in Z_k}y_i,\qquad r_k^2\le s_kt_k,\qquad r_k,s_k,t_k\ge0 .
\end{equation}
Charge $b_kt_k$ in the objective in place of $\sum_{i\in G_j} c_{ij} z_{ij}$. If $Z_k$ is empty, i.e., all the costs of the group are positive, we can substitute $u_k$ for $r_k$. The factor $b_k$ in~\eqref{eq:cost} is there for numerical reasons only. Without it we would define $s_k=\sum_{i\in P_k}y_i/c_{ij}$ and charge $t_k$, with coefficients $1/c_{ij}$ that depend on the scale of the costs. With it, the coefficients $b_k/c_{ij}$ are at most one.

Replacing all the groups in the list in this way gives the projected formulation, denoted by \proj{}.

\begin{proposition}\label{p:equal}
For fixed values of all retained variables (all but the eliminated $x_{ij}$ and $z_{ij}$), including the group totals and the binary opening variables $y_i$, the substitution preserves feasibility and the least attainable cost. It can be applied simultaneously to all the groups of all the customers.
\end{proposition}
\begin{proof}
Consider the $k$-th group. Every feasible allocation satisfies \eqref{eq:domain}, by the demand constraint and the links. A zero total needs no allocation. If a facility in $Z_k$ is open, it can supply the entire total at no cost. In either case we take $r_k=t_k=0$ whenever \eqref{eq:cost} is present. In the remaining case $u_k>0$ and \eqref{eq:domain} ensures that some facility in $P_k$ is open. Denote the open facilities in $P_k$ by $S$. The Cauchy--Schwarz inequality $(\sum_i\alpha_i\beta_i)^2\le(\sum_i\alpha_i^2)(\sum_i\beta_i^2)$, with $\alpha_i=\sqrt{c_{ij}}\,x_{ij}$ and $\beta_i=1/\sqrt{c_{ij}}$, gives
\[
 u_k^2=\left(\sum_{i\in S}x_{ij}\right)^2
 \le \left(\sum_{i\in S} c_{ij} x_{ij}^2\right)\left(\sum_{i\in S}1/c_{ij}\right).
\]
Equality holds when the $\alpha_i$ are proportional to the $\beta_i$, that is, for $x_{ij}=u_k b_k/(c_{ij} s_k)$ on $S$, with the other allocations zero. Each share is at most $u_k\le1$. Setting $z_{ij}=x_{ij}^2$ gives the minimum cost $b_k u_k^2/s_k$, precisely the cost in~\eqref{eq:cost} at $r_k=u_k$, $t_k=u_k^2/s_k$. This construction recovers a least-cost allocation even if the solver returns a larger $t_k$. The retained constraints depend on the eliminated allocations only through the group totals. Hence the constructions can be made independently, even when several groups share the same opening variables.
\end{proof}

To illustrate a natural application of \proj{}, consider the case where the facilities are divided into regions and the model contains a \emph{quota} for each region, that is, a constraint that bounds the total demand served from that region. For each customer, the columns then coincide within a region and differ between regions. We thus have one group per customer and region, like the two pairs in the example with four facilities. A capacity constraint on a single facility distinguishes that facility's allocation from the others. We keep this allocation explicitly and can still project the rest. With separate capacities on every facility, this test will usually find nothing to do.

\subsection{The effect on the continuous relaxation}

For fractional values of the opening variables $y_i$, \proj{} can give a weaker bound than the original formulation. To see where the loss comes from, consider an intermediate model between the original one and \proj{}, denoted by \nolinks{}. In words, \nolinks{} is the original model in which the links of the grouped allocations with a positive cost are dropped, hence the name, and~\eqref{eq:domain} is added. It has as many allocations and cones as the original model, so that nothing is gained in size. We consider it because \proj{} changes the original model in two ways: it relaxes the links, and it eliminates the allocations together with their cones. \nolinks{} makes only the first change. In our experiments, starting with Table~\ref{tab:loc}, the comparison between the original model and \nolinks{} thus shows the effect of relaxing the links, and the comparison between \nolinks{} and \proj{} that of a smaller model.

More precisely, in each group \nolinks{} keeps the allocations, their cones and~\eqref{eq:domain}, removes the individual links $x_{ij}\le y_i$ for $i\in P_k$ and retains the links for $i\in Z_k$. For any fixed values of $u_k$ and of the variables $y_i$, the minimum group costs in \nolinks{} and \proj{} coincide, so the whole loss is due to the removed links. Let $\rho$ be the ratio between the largest and the smallest positive unit cost in the group. Whenever the minimum group cost in \proj{} is positive, the one in the original formulation is at most $(1+\rho)^2/(4\rho)$ times as large, and this bound is attained for every $\rho$. In particular, if all the positive costs in the group are equal, nothing is lost. The loss is thus the price we pay for different costs. The bound concerns a single group at fixed values of $u_k$ and of the $y_i$, not the percentage change in the value of the entire relaxation. Moreover, these statements refer to the mathematical relaxations, before a solver applies its own presolve and cuts. The proofs, and a condition that tells whether a loss occurs at a given point, are in Appendix~\ref{app:loc}.

\paragraph{Implementation.}
We now describe how our implementation identifies the groups and builds \proj{}. It accepts three kinds of input. The first is the model~\eqref{fl:obj}--\eqref{fl:dom} alone, with no other variable or constraint. Each customer is then a single group that contains all the facilities. If this test fails, we apply the test of Section~\ref{sec:groups} to look for groups inside a larger model, which may contain other variables and constraints. Both tests require the cones~\eqref{fl:cone} in the input. The third kind is the quadratic formulation without the perspective, where the cost $\sum_{ij}c_{ij}x_{ij}^2$ appears directly in the objective, with the links~\eqref{fl:link} but without the variables $z_{ij}$ and the cones. We accept it only as a whole model, without side constraints. Proposition~\ref{p:equal} still applies because the cost for given integer values of the opening variables $y_i$ is the same, so that we build the same \proj{}. The comparison of the relaxations above concerns the perspective input only.

For numerical safety, the implementation projects a group, or a whole customer in the first and third kind of input, only if its positive costs lie in $[10^{-6},10^9]$ and the largest is at most $10^6$ times the smallest. Otherwise it leaves the group, or the model, as it is. It also gives $s_k$ and $t_k$ explicit bounds that leave the value of the relaxation unchanged (see Appendix~\ref{app:loc}).

A model may write its cones on copies of the opening variables. For this case we have an optional first step, which we added after the main experiments (Section~\ref{sec:end}) and is not used unless we say so. If a continuous variable $v$ appears in an equality $av+bw=0$ with $a,b\ne0$ and no other term, we replace $v$ by $kw$ in the whole model, with $k=-b/a$. We intersect the bounds of $w$ with those of $v$ divided by $k$, exchanged if $k<0$, and delete the constraint. A variable with equal bounds is replaced by its value. We repeat until nothing changes, and give up if a constraint left without variables is violated. At the end we recover $v=kw$ in the reverse order.

\subsection{Facility location with and without the allocations}

We use all thirty $250\times250$ K\"orkel--Ghosh (KG) instances~\citep{Koerkel89,Ghosh03} from \href{https://www.algo.rwth-aachen.de/ufllib/}{UflLib}. Following \citet[Section~5.1]{FischettiLjubicSinnl17}, we use the connection costs as coefficients of squared allocations. We built the perspective models ourselves, in the form~\eqref{fl:obj}--\eqref{fl:dom}. On KG the costs for a customer never differ by more than a factor of two, so that the group cost can fall by at most one ninth in the projection. We then fixed a further set of forty instances, the first five files of each of eight other UflLib families in the natural order of their names, and applied the same construction. These are public cost data. In contrast, the quadratic and perspective files of the \code{squfl} series in \href{https://www.minlplib.org/}{MINLPLib}~\citep{BussieckDrudMeeraus03} are existing formulations. We use both versions of the same fourteen instances.

\begin{table}[tb]\centering
\caption{Separable quadratic facility location with Gurobi. Parentheses give the number of runs per method. $N$ is the number of runs closed within the time limit of 300 seconds, and $T$ is the geometric mean of the times in seconds, with a shift of one second, where every run that is not closed counts for 300 seconds. Native uses the input as given. \nolinks{} keeps the allocations and \proj{} eliminates the eligible groups. A dash means that the comparison does not apply.}\label{tab:loc}
\small
\begin{tabular}{lrrrrrr}
\toprule
&\multicolumn{2}{c}{Native}&\multicolumn{2}{c}{\nolinks{}}&\multicolumn{2}{c}{\proj{}}\\
\cmidrule(lr){2-3}\cmidrule(lr){4-5}\cmidrule(lr){6-7}
Input&$N$&$T$&$N$&$T$&$N$&$T$\\\midrule
\LocationRows
\bottomrule
\end{tabular}
\end{table}

Consider the first row of Table~\ref{tab:loc}. Each input has 62,500 allocation cones. With one group per customer we need at most 250. Dropping the individual positive-cost links already raises the number of closures from \kgBase{} to \kgDrop{}. Yet the formulation that still contains the allocations takes \kgDropTime{} seconds on our measure, compared with \kgProjTime{} after projection. Since the relaxations of \nolinks{} and \proj{} have the same value, a better initial continuous bound cannot account for this difference. For the \kgComplete{} KG instances with all three initial relaxation values available, the linked and projected values differ by less than $0.0001\%$. We could not measure this difference on the other \kgIncomplete{}. The \nolinks{} count ranges from \kgStrict{} without repairs, i.e., without recomputing a returned allocation that fails the check in the input model (Appendix~\ref{app:loc}), to \kgLoose{} if we accept repaired solutions without checking their gaps. Neither alternative changes the count for \proj{}.

The counts on KG depend on the tolerance on the gap, which is $0.01\%$. Within the time limit the original formulation explores only \kgNativeNodes{} nodes in the median run. On the \kgOpen{} runs it leaves open, its final bound is at most \kgOpenMax\% below the best verified cost, with a median of \kgOpenMed\%. In \kgOpenNear{} of these runs the bound is already within the tolerance of the best verified cost, so that a better solution would have closed them. To see the effect of the tolerance we made some additional runs with seed 0. With a tolerance of $0.1\%$ the original formulation closes \optLoose{} of the 30 instances instead of \optNative{}, and $T$ falls from \optNativeTime{} to \optLooseTime{} seconds. On the same instances \proj{} takes \optProjTime{} seconds with the stricter tolerance, a value of $T$ about \optTimes{} times smaller. The gain on KG is therefore mainly a matter of time. We also forced Gurobi to use conic relaxations at the nodes or linear cuts. The original formulation closes \optConic{} instances with the former and none with the latter, whereas \proj{} closes all 30 in both cases. Conic relaxations had already proved the better choice for this formulation with CPLEX~\citep[Section~5.3]{FischettiLjubicSinnl17}. Appendix~\ref{app:loc} gives the complete results.

The second row gives a more cautious picture. On the other UflLib families, \nolinks{} does not help. Its count is even below that of the input model, because on one instance three runs miss the tolerance by very little. Projection brings the count from \ufBase{} to \ufProj{} out of 120, with no loss of a previously closed run. Five of the six additional closures come from two instances of the family Uniform. In this family the initial relaxation value falls by about \fallUniform{}\% at the median. On the family FPP11 no method closes a run and the median gap between the final bound and the best verified cost across runs increases from \fppBase{} to \fppProj{} with projection. In three of the eight families, FPP11 among them, the median initial relaxation value falls by more than 80\% and no method closes a run. In these families the largest positive cost for a customer is typically \rhoLow{} to \rhoHigh{} times the smallest, whereas in the other five the typical ratio stays below \rhoRest{}. The extended results report all eight families.

The last two rows of the table concern the same instances in two formulations. Here every applicable method, including the original formulation, closes every run. The comparison is thus one of computing times only.

The same is true of eight perspective models from CBLIB with up to 30 facilities and 300 customers, which we recognize after substituting the copies of the opening variables. All 24 runs close with every method. Counting the substitution, $T$ is \pscProjTime{} seconds with \proj{}, compared with \pscNativeTime{} for the original formulation and \pscDropTime{} for \nolinks{}. The substitution alone does not reduce the time. On these small models the substitution and the test together take longer than solving the projected formulation. The times are in the extended results, a report that accompanies the programs.

\paragraph{Side constraints.}
In the instances above we project each customer as a whole. To study side constraints that distinguish the allocations of a customer, we added two kinds of them to the perspective model on the same seventy cost matrices, the thirty of KG and the forty from the other families. The parameter $K$ is the nominal number of groups per customer; with the second kind the actual number can be smaller, because for a given customer an interval may contain fewer than two facilities. For the first kind, \emph{regions}, we sort the facilities by opening cost and split them into $K$ blocks of equal size. Each region may serve at most $1.1/K$ of the total demand, i.e., 10\% more than an equal share. We thus add $K$ constraints, and all customers have the same $K$ groups. For the second kind, \emph{delivery}, we split the range of the unit costs into $K$ intervals of equal width and let $\tau_{ij}\in\{1,\dots,K\}$ be the interval of $c_{ij}$, like a delivery time in days. A single constraint bounds the average delivery time over the customers, and the groups now differ from customer to customer. The second kind favors the projection by construction, because the costs within a group are similar. We used $K=2,5,10$ on KG and $K=5$ on the other families, for 260 models and 780 runs per method.

The cost data are public, but the additional constraints are our own choice. The right-hand side of the delivery constraint is computed from a solution that \proj{} finds for the model without it. We fixed them before these runs, together with the values of $K$ and the format of Table~\ref{tab:side}, after a pilot on synthetic matrices only. Appendix~\ref{app:loc} gives the exact definitions.

\begin{table}[tb]\centering
\caption{Location with side constraints. With regions, each of $K$ blocks of facilities serves at most $1.1/K$ of the demand. With delivery, one constraint bounds the average of a cost band from 1 to $K$. Each row refers to the 30 KG instances or to the 40 instances of the other UflLib families, with three seeds each. $N$ and $T$ are as in Table~\ref{tab:loc}, so that $N$ is out of 90 runs on KG and out of 120 on the other families. Ratio is the geometric mean of the time of Native over that of \proj{}, both increased by one second as in $T$, with its 95\% bootstrap interval over the cost matrices.}\label{tab:side}
\footnotesize\tabcolsep=4.2pt
\begin{tabular}{llrrrrrrrrc}
\toprule
&&&\multicolumn{2}{c}{Native}&\multicolumn{2}{c}{\nolinks{}}&\multicolumn{2}{c}{\proj{}}&\multicolumn{2}{c}{Native/\proj{}}\\
\cmidrule(lr){4-5}\cmidrule(lr){6-7}\cmidrule(lr){8-9}\cmidrule(lr){10-11}
Costs&Constraint&$K$&$N$&$T$&$N$&$T$&$N$&$T$&Ratio&Interval\\\midrule
\SideRows
\bottomrule
\end{tabular}
\end{table}

On KG with two groups per customer \proj{} closes nearly all the runs, and the time ratio is \sideRTwoRatio{} for regions and \sideBTwoRatio{} for delivery. With five groups the ratio falls to \sideRFiveRatio{} and \sideBFiveRatio{}. With ten regions there is practically no gain left. Only \sideRTenProj{} runs of 90 close and the ratio is \sideRTenRatio{}. With ten delivery times it is still \sideBTenRatio{}. The more groups the constraints distinguish, the less there is to gain. \nolinks{} explains little of the gain, so what matters is the change of representation that eliminates the allocations.

On KG with two regions the final bounds of the original formulation are again close to the best cost, with a median distance of \sideRTwoNatGap{}. The same holds for delivery, where the median distance is at most \sideBNatGapMax{}. With a tolerance of $0.1\%$ and seed 0, however, the original formulation closes only \sideRTwoNatLoose{} of the 30 instances with two regions and \sideRFiveNatLoose{} with five, against \sideRTwoProjLoose{} and \sideRFiveProjLoose{} for \proj{}. On these models the gain does not depend only on the last few hundredths of a percent.

On the other families the number of closures goes from \sideURFiveNat{} to \sideURFiveProj{} out of 120 with regions and from \sideUBFiveNat{} to \sideUBFiveProj{} with delivery. The time ratios are \sideURFiveRatio{} and \sideUBFiveRatio{}. With regions no method closes a run on five of the eight families. On four of them, including the three where the relaxation falls by more than 80\% when we project whole customers, the final bound of \proj{} is worse than that of the original formulation at the median. With delivery the costs within a group are similar and the relaxation of these three families hardly changes on the nine instances of fifteen where we could compute it for both formulations, so that \proj{} closes all the runs on two of them. In no row of the table does \proj{} lose a run that the original formulation closes. The same holds in a final test on KG matrices of size 500 and 750 and on 35 UflLib instances not used before (Appendix~\ref{app:loc}). Without side constraints \proj{} closes all \scaleKGRuns{} runs on the larger KG matrices and the original formulation \scaleKGNat{}, and with five regions on the new instances the closures are \scaleUflProj{} and \scaleUflNat{} out of \scaleUflRuns{}.

When every facility has its own capacity, all the allocations of a customer are distinguished and the test abstains. The extended results report two such models, together with six small variants of the same FrontierOR instances~\citep{KongEtAl26} in which a quota or a single capacity leaves large groups.

\paragraph{Relation to Benders decomposition.}
For a whole customer, Benders decomposition~\citep{FischettiLjubicSinnl17} can use the least allocation cost to separate cuts during optimization. Here we write the cost explicitly for each group and leave the group totals in the model. This also covers a customer split by a quota. The result is a static model. It needs no callback or stabilization, it can be passed to a different solver, and it can coexist with constraints on the group totals.

When the input is known to be a plain facility location problem, a dedicated code is the natural choice. As expected, such a code is faster on KG. With one thread, our implementation of the method of \citet{FischettiLjubicSinnl17} is about \bdRatioTimes{} times faster than \proj{} in building and solving the model, and the original code about \bdRatioFlsTimes{} times. Appendix~\ref{app:benders} gives the details.

\paragraph{The cost of recognition.}
We stress that the times in our tables are charged in full. For every method that changes the formulation, $T$ includes the test, the construction of the new model, the recovery of the solution and its verification in the input model. The only exceptions are the Xpress and SCIP rows of Table~\ref{tab:port}, where the structure is given and no test is run. In particular, the time of \kgProjTime{} seconds on KG includes reading the structure from a model already in memory and verifying the recovered solution. The median time for the test alone was \kgRecognition{} seconds. The median for recovery and checking was \kgRecovery{} seconds. These are separate medians, so they cannot be added to obtain a share of the shifted geometric mean.

\paragraph{Other solvers.}
The change in representation can also help another solver. On KG, both Xpress and SCIP close all runs after projection (Table~\ref{tab:port}). For these two solvers we built both formulations directly from the cost data and kept the default options. Their results test the portability of the reformulation. With the original formulation the tolerance plays a smaller role here than with Gurobi. Of the \xpOpen{} open runs with Xpress, \xpNear{} have a final bound within $0.05\%$ of the best verified cost, whereas in the other \xpFar{} the bound is more than $10\%$ below it. With SCIP it is always more than $80\%$ below. Only the Gurobi comparison on KG includes automatic recognition. We used different machines for some of the tests and do not rank the solvers.

\begin{table}[tb]\centering
\caption{Thirty KG cost matrices with three seeds per solver. Native is the linked perspective formulation. The Xpress and SCIP tests use the given structure. $N$ and $T$ are as in Table~\ref{tab:loc}.}\label{tab:port}
\begin{tabular}{lrrrr}
\toprule
&\multicolumn{2}{c}{Native}&\multicolumn{2}{c}{\proj{}}\\
\cmidrule(lr){2-3}\cmidrule(lr){4-5}
Solver&$N$&$T$&$N$&$T$\\\midrule
\PortRows
\bottomrule
\end{tabular}
\end{table}

\section{Bin packing}\label{sec:bpp}

There are $n$ items with positive integer weights $w_i$, to be loaded into identical bins of integer capacity $C\ge\max_iw_i$, and we minimize the number of bins used. Let $y_j=1$ if bin $j$ of the $k$ available is used and $x_{ij}=1$ if it contains item $i$. The \emph{plain} assignment model reads
\[
 \min\Big\{\sum_{j=1}^{k}y_j\,:\ \sum_{j=1}^{k}x_{ij}=1\ \forall i,\ \ \sum_{i=1}^{n}w_ix_{ij}\le C\,y_j\ \forall j,\ \ x,y\ \text{binary}\Big\}.
\]
An assignment model also numbers the bins, and such a number, or \emph{label}, carries no information. Symmetry-breaking constraints and fixings are written in terms of the labels and look like restrictions on where an item can go, but they only pick a representative among packings that differ in the labels. Two formulations, L and T (say), add constraints of this kind to the plain model. Both use the bins in order, i.e., $y_j\ge y_{j+1}$. L adds the links $x_{ij}\le y_j$, whereas T sets $x_{ij}=0$ for every $j>i$. Neither variant changes the optimal value, since the bins of any packing of the plain model can be renumbered to satisfy the extra constraints. We drop them and describe each bin by a path in a network.

The input model does not declare any of this, so we first have to recognize the bins, the items and the constraints that only break the symmetry. Our test requires a linear minimization model with integral data and binary variables, in which the assignment variables cost nothing and all bins have the same positive cost. It sets aside the $n$ assignment constraints and the $k$ capacity constraints, and checks that they form the plain model, with exactly one variable for each item and bin, the same weight in every bin and a single capacity. It then classifies every remaining constraint or fixing as a link $x_{ij}\le y_j$, an order between two bins or a fixed assignment $x_{ij}=0$. No fixing of a variable $y_j$ is accepted. For the fixings it looks for an order of the bins, compatible with the ordering constraints, and for an order of the items in which the $\ell$th item is allowed in each of the first $\min\{\ell,k\}$ bins. With these two orders the renumbering argument above applies, hence the extra constraints can be dropped without changing the optimal value. This covers L, T and the two together. If a single constraint, variable or cost term remains unexplained, the test abstains and the model is passed to the solver unchanged. Appendix~\ref{app:bpp} gives the renumbering in detail, together with two further ordering rules that the test accepts.

\begin{figure}[tb]
\centering
\begin{tikzpicture}[x=1cm,y=1cm,>=stealth,
 state/.style={draw,rounded corners=3pt,minimum width=14mm,minimum height=7mm,inner sep=2pt},
 edge/.style={->,semithick,draw=black!75},
 chosen/.style={->,line width=1.6pt,draw=blue!60!black},
 secondbin/.style={->,line width=1.6pt,draw=orange!85!black},
 qty/.style={fill=white,inner sep=1.4pt,font=\small},
 hi/.style={state,draw=blue!60!black,fill=blue!5,thick}]
\node[hi] (s) at (0,0) {$(1,10)$};
\node[state] (a) at (5,1.65) {$(2,10)$};
\node[hi] (b) at (5,0) {$(2,6)$};
\node[state] (c) at (5,-1.65) {$(2,2)$};
\node[hi] (z) at (10,0) {sink};
\node[font=\small] at (2.5,2.12) {Items of weight 4};
\node[font=\small] at (7.5,2.12) {Items of weight 3};
\draw[edge] (s) -- node[qty] {0} (a);
\draw[draw=orange!85!black,line width=1.6pt] ([yshift=.8pt]s.east) -- ([xshift=-5pt,yshift=.8pt]b.west);
\draw[draw=blue!60!black,line width=1.6pt] ([yshift=-.8pt]s.east) -- ([xshift=-5pt,yshift=-.8pt]b.west);
\fill[black!85] (b.west) -- ([xshift=-7pt,yshift=3pt]b.west) -- ([xshift=-7pt,yshift=-3pt]b.west) -- cycle;
\path (s) -- node[qty] {\textbf{1}} node[below=3pt,font=\small] {flow $=2$} (b);
\draw[edge] (s) -- node[qty] {2} (c);
\draw[edge] (a.east) to[out=0,in=105] node[qty] {1} (z.north);
\draw[edge] (a.south east) to[out=-5,in=135] node[qty] {2} (z.north west);
\draw[secondbin] ([yshift=5pt]b.east) to[out=14,in=166] node[qty] {\textbf{0}} ([yshift=5pt]z.west);
\draw[edge] (b) -- node[qty] {1} (z);
\draw[chosen] ([yshift=-5pt]b.east) to[out=-14,in=194] node[qty] {\textbf{2}} ([yshift=-5pt]z.west);
\draw[edge] (c.east) to[out=0,in=235] node[qty] {0} (z.south west);
\end{tikzpicture}
\caption{The network for capacity $C=10$ and items of weights 4, 4, 3 and 3. Its paths are all the fillings of one nonempty bin, and the number on an arc is $q$. The blue and orange paths are a packing in two bins. The arc they share carries two units of flow, and its number 1 says that both bins take one item of weight 4.}\label{fig:binflow}
\end{figure}
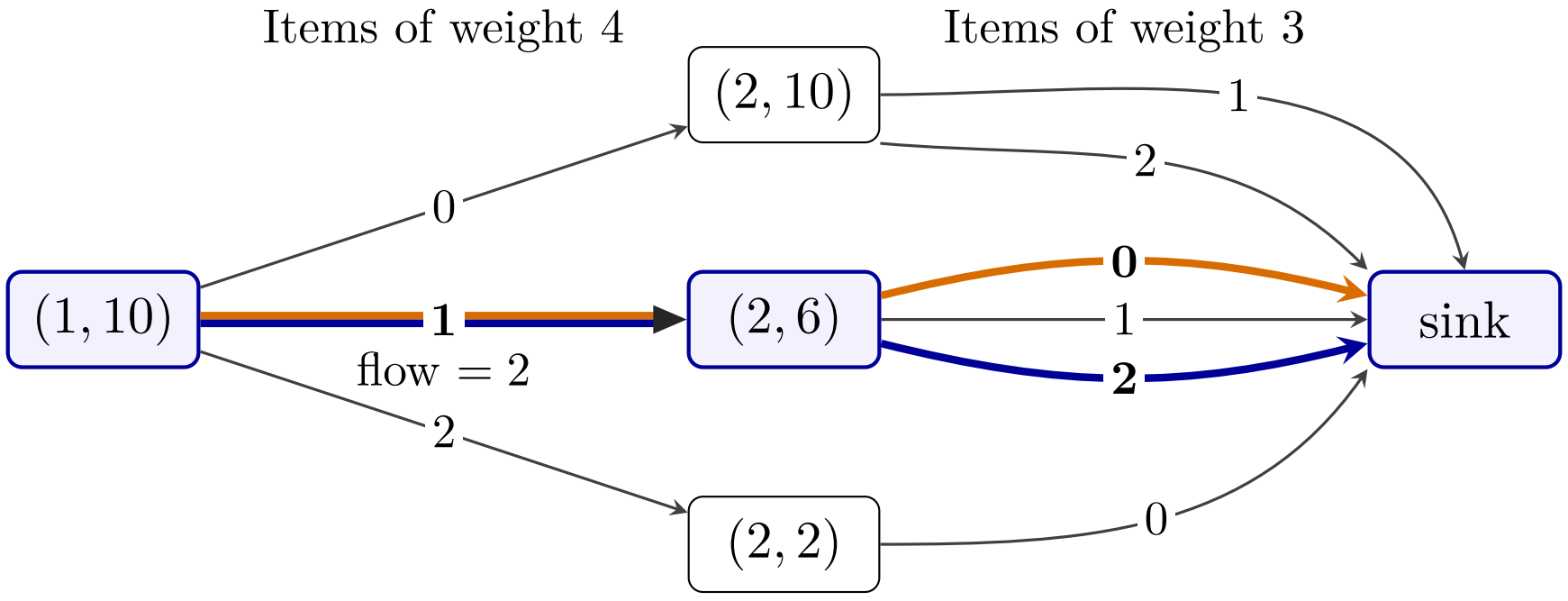

In the arc-flow model of \citet{ValerioDeCarvalho99}, each way of filling a bin is a path in an acyclic network. We collect the items of equal weight into types. Type $t$ has $d_t$ items of weight $a_t$, and the types are numbered by decreasing weight. Our layered network uses graph compression, following \citet{BrandaoPedroso16}. In state $(t,r)$ type $t$ comes next and $r$ units of capacity are left. Starting from the source $(1,C)$, the arcs
\[
 (t,r)\ \longrightarrow\ (t+1,\,r-qa_t),\qquad q=0,1,\dots,\min\{d_t,\lfloor r/a_t\rfloor\},
\]
put $q$ items of type $t$ in the bin. After the last type, the states of a nonempty bin are merged into a single sink. Figure~\ref{fig:binflow} shows the network for $C=10$ and items of weights 4, 4, 3 and 3. There the path through $(2,6)$ with $q=1$ and then $q=2$ fills the bin exactly.

We minimize the integer flow from the source to the sink, at most $k$. For each type $t$, the flows on its arcs, weighted by $q$, add up to $d_t$. A packing gives such a flow: each nonempty bin, with its items in type order, is a path. Conversely, an integer flow decomposes into paths, one for each bin, and distributing the items of each type among them in any order gives $x$ and $y$ at the same cost, up to a renumbering of the bins. The reader is referred to \citet{ValerioDeCarvalho99} and \citet{BrandaoPedroso16} for details.

The linear programming (LP) bound can be much stronger after the reformulation. With three bins, $C=10$ and three items of weight 6, the LP relaxation of the assignment model has value 1.8, the total weight divided by $C$. No path takes more than one item, so the LP relaxation of the arc-flow model has value 3.

Before compression the network has at most $(C+1)\sum_t(1+d_t)$ arcs. We limit the size of the network, both before and after compression (the extended results give the values). When a limit is exceeded, \emph{arc-flow} returns to the original assignment. The \emph{full} procedure first looks, by simple heuristics such as first fit and best fit, for a packing whose number of bins equals a combinatorial lower bound (Appendix~\ref{app:bpp}), which proves optimality without a graph. If the network is too large, it replaces the assignments of items with the same weight and the same allowed bins by integer counts, as in orbital shrinking \citep{FischettiLibertiEtAl17}. Orbital shrinking gives a relaxation in general. Here the counts are exact in the absence of individual links, as shown in Appendix~\ref{app:bpp} together with the other details. Heuristics and formulations are standard \citep{DelormeIoriMartello16}. Smaller models have been proposed \citep{DelormeIori20}, and \citet{deLimaEtAl22} survey the approach. We keep the basic network because we want to measure the effect of the recognition.

We use two panels of instances. The first is the one on which we designed and tuned the procedure, and we call it the \emph{development} panel. It has 52 instances, each given by a capacity and a list of item weights, written as 84 assignment models, 20 plain, 32 of type L and 32 of type T. Results on instances used for tuning may be optimistic. We therefore fixed a second, \emph{additional} panel afterwards. It has forty further instances from five BPPLIB sources \citep{DelormeIoriMartello18}, none of them used during development, each as a plain and a T model. With three seeds, the two panels give 252 and 240 runs.

\begin{table}[tb]\centering
\caption{Bin packing with Gurobi. Aggressive presolve sets the parameters \code{Presolve} and \code{Symmetry} to 2, their most aggressive value. It closes one more run on the development panel and four fewer on the additional one. Warm start keeps the assignment formulation. Arc-flow returns to that formulation if the network is too large. The full procedure also tries to certify a packing and can use counts. $N$ and $T$ are as in Table~\ref{tab:loc}.}\label{tab:pack}
\begin{tabular}{lrrrr}
\toprule
&\multicolumn{2}{c}{Development (252 runs)}&\multicolumn{2}{c}{Additional (240 runs)}\\
\cmidrule(lr){2-3}\cmidrule(lr){4-5}
Method&$N$&$T$&$N$&$T$\\\midrule
\PackRows
\bottomrule
\end{tabular}
\end{table}

To avoid crediting the reformulation with the effect of a good starting solution, the warm-start control gives the packing found by the heuristic search of the full procedure to the assignment model received in input, be it plain, L or T, whereas arc-flow skips the search. On the additional panel the warm start raises the count from \bpBase{} to \bpStart{} and arc-flow gives \bpArc{} (Table~\ref{tab:pack}). When we can build the network it closes all \builtCases{} runs, against \builtNative{} for the original assignment and \builtWarm{} with a warm start. On the other 84 runs the network exceeds our limits and arc-flow returns to the original assignment, closing 45 of them against 46 with a warm start. Over the whole additional panel arc-flow gains \arcWon{} closures and loses \arcLost{} against the warm start.

Against the warm start the full procedure gains \bpWin{} closures and loses \bpLoss{}, with gains on \bpVectors{} distinct instances across four sources. Against arc-flow it gains \afWin{} and loses \afLoss{}, and all \afWin{} gains come from a single source of the five, \texttt{ANI\_AI}. The stronger evidence is therefore for changing the assignment formulation. The additional benefit of the complete procedure is more localized.

In an exploratory test with SCIP 9.1 and one seed on a shared machine, GCG \citep{GamrathLubbecke10}, a solver that applies a Dantzig--Wolfe reformulation automatically, closed \gcgAll{} of the 84 development inputs against \gcgStatic{} for SCIP with our arc-flow procedure, counting as unclosed \gcgFail{} GCG failures and two GCG claims with an invalid bound, and \gcgBig{} against \gcgFallback{} for SCIP on the original formulation on the 28 inputs whose network was too large. We did not compare with dedicated bin packing codes.

\section{Cutting stock: minimizing trim loss}\label{sec:tls}

A wide roll of paper is cut into narrower rolls, and the width left over is the \emph{trim loss}, to be minimized while meeting the demand for every width. For example, a cutting pattern that yields three pieces of a certain width and is used ten times supplies $3\times10=30$ rolls of that width. With $x_{ph}$ pieces of width $p$ in pattern $h$, $y_h$ uses of the pattern and a demand $D_p$, we need
\[
 \sum_h x_{ph} y_h \ge D_p ,
\]
where both factors are integer variables. Bilinear models of this kind have a long history in the paper industry \citep{Harjunkoski96}. \citet{Harjunkoski98} reformulated their demand constraints with geometric means, and \citet{Lubin16} showed that second-order cones can express them. Both transformations serve the same purpose. A product of two variables is not convex, and a solver has to linearize it or to refine an approximation of it by additional branching. After the transformation the model is convex once integrality is relaxed, so that branch and bound on the integer variables is enough, and the integer solutions are the same. Our input consists of the six conic instances contributed by Miles Lubin to \href{https://cblib.zib.de/download/readme.txt}{CBLIB} \citep{Friberg16}.

In these files the product is no longer written anywhere. The conic form rests on the identity $xy=(1+x)(1+y)-x-y-1$. With $x=3$ pieces and $y=10$ uses, the file computes $s=(1+x)^2=16$ and $t=(1+y)^2=121$, and has a continuous variable $r$ with $r^2\le st$, so that $r$ can reach 44 and no more. The demand constraint contains $r-x-y$, which is at most $44-3-10=31$, the 30 rolls plus one. The constraint sees the product only if $r$ takes its largest value, namely $\sqrt{st}=(1+x)(1+y)$, and the cone does not force it to. We can assume it when $r$ is \emph{private}, i.e., it has no cost and no bounds (not even nonnegativity) and occurs only in its cone and in this one constraint. Raising a private variable cannot spoil any other constraint, so we push $r$ to 44 and remove it.

In the files, each of the two factors $x$ and $y$ of a product is zero or takes a value from a finite \emph{menu} of positive integers. A \emph{selector} $u_i$ records the choice of the value $a_i$ from the menu of $x$. The selectors are nonnegative integer variables with an explicit constraint $\sum_iu_i\le1$, hence $x=\sum_ia_iu_i$, and with other coefficients they give $s=(1+x)^2$ as a linear expression. Selectors $v_j$ and values $b_j$ do the same for $y$ and $t$.

A demand constraint of the file collects a set $H$ of products, one for each pattern (the width $p$ is fixed and we omit it), each with its two menus and its own cone, and asks that the terms $r_h-x_h-y_h$ add up to at least a constant $d$. If every $r_h$ is private we set it to its largest value $(1+x_h)(1+y_h)$. Each term becomes $1+x_hy_h$, and with $D=D_p$ the constraint is
\begin{equation}\label{tl:prod}
 \sum_{h\in H}x_h y_h\ge D:=d-|H| .
\end{equation}
The test requires unscaled cones (written as $r_h^2\le s_ht_h$, with no multiplier), private $r_h$ and $D\ge1$, and keeps all other constraints on the selectors. It declines if the linearization would need more than 100,000 additional variables $w$, as defined below.

To linearize~\eqref{tl:prod} we use a special case of the inductive linearization of \citet{Mallach21}, and refer to that paper for the general construction. Let $I_h$ and $J_h$ index the two menus of product $h$, with values $a^h_i,b^h_j$ and selectors $u^h_i,v^h_j$. For each pair of options we add a continuous variable $w^h_{ij}\ge0$, used by product $h$ alone even when several products share a menu. Omitting the superscript $h$, we impose
\begin{equation}\label{tl:tr}
 \sum_jw_{ij}\le u_i\quad\forall i,\qquad \sum_iw_{ij}\le v_j\quad\forall j,
\end{equation}
and we write the demand, without $r_h$ and the cones, as
\begin{equation}\label{tl:cov}
 \sum_{h\in H}\sum_{i\in I_h,\,j\in J_h}\min\{D,a^h_i b^h_j\}\,w^h_{ij}\ge D .
\end{equation}
The cap at $D$ is a coefficient tightening: it does not change the feasible integer choices and can only strengthen the LP relaxation. To understand the logic of this construction, think of $w$ as a unit shipped between the two selected options, with nothing shipped if a menu selects nothing. More flow only helps to meet the demand, so upper bounds on the row and column sums suffice, and we call the transport \emph{partial}. Constraints~\eqref{tl:tr} are the special case of \citet[Eq.~(10)]{Mallach21} obtained by multiplying each of the two constraints $\sum_iu_i\le1$ and $\sum_jv_j\le1$ by the selectors of the other menu, and writing $w_{ij}$ for $u_iv_j$.

Under the conditions of the test, an integer choice of the selectors is feasible for the conic input if and only if it is feasible for partial transport, at the same cost. The same holds for a \emph{compact} linearization with one continuous variable per option of the shorter menu, whose LP relaxation is never stronger than that of transport and can be strictly weaker. Appendix~\ref{app:tls} gives the proof and the compact model, and the extended results compare the two LP bounds.

\paragraph{Results.}
Table~\ref{tab:tls} reports the results of our reformulation on the six instances, with three seeds and four solvers. Conic input is the file as given. \code{Direct} is the control procedure that stops as soon as the products are visible: it removes the cones and the variables $r_h$, and submits~\eqref{tl:prod} to the solver as a bilinear constraint. The other two methods also linearize the products. \code{Transport} is the partial transport model, in which~\eqref{tl:tr} and~\eqref{tl:cov} replace the cones and the demand constraints, with one variable $w_{ij}$ for each pair of options of the two menus. \code{Compact} is the smaller linearization with one continuous variable for each option of the shorter menu, defined in Appendix~\ref{app:tls}.

\begin{table}[tb]\centering
\caption{Trim loss. Each entry refers to 18 runs. \code{Direct} uses the recovered bilinear products. \code{Compact} and \code{Transport} are linear formulations. Dashes denote combinations that we did not run: we use HiGHS as a linear solver, hence only on the two linear formulations. $N$ and $T$ are as in Table~\ref{tab:loc}.}\label{tab:tls}
\small
\begin{tabular}{lrrrrrrrr}
\toprule
&\multicolumn{2}{c}{Conic input}&\multicolumn{2}{c}{\code{Direct}}&\multicolumn{2}{c}{\code{Compact}}&\multicolumn{2}{c}{\code{Transport}}\\
\cmidrule(lr){2-3}\cmidrule(lr){4-5}\cmidrule(lr){6-7}\cmidrule(lr){8-9}
Solver&$N$&$T$&$N$&$T$&$N$&$T$&$N$&$T$\\\midrule
\TrimRows
\bottomrule
\end{tabular}
\end{table}

With Gurobi, recovering the products already accounts for most of the improvement in Table~\ref{tab:tls}. The difference between \tlsDir{} and \tlsProj{} closures hinges on one integrality check in our verification of the returned solutions (Appendix~\ref{app:tls}). Allowing there an integrality tolerance of $10^{-5}$ instead of $10^{-6}$ before the solution is rounded and checked in rational arithmetic gives \tlsStatus{} closures for both, with \tlsAltTime{} seconds for \code{Direct} against \tlsProjTime{} for \code{Transport}. We therefore see no clear advantage of linearization over \code{Direct} with Gurobi. With Xpress the two methods close the same twelve runs, and \code{Direct} takes less than half the time. With SCIP, instead, \code{Transport} closes three more runs. The comparison with the compact linearization is more consistent: \code{Transport} closes more runs with each of the four solvers.

All the differences in the number of closures come from two instances, \texttt{tls5} and \texttt{tls6}, which \citet{Lubin16} had already solved to optimality in conic form. Every tested combination of method and solver closes \texttt{tls2} and \texttt{tls4}, and none closes \texttt{tls7} or \texttt{tls12}. With Gurobi, \code{Direct} is faster than \code{Transport} on \texttt{tls5}, while on \texttt{tls6} the order depends on the seed. On \texttt{tls12} the final bound of \code{Direct} is better than those of the two linear formulations (see the extended results). The six instances also belong to a single family, so that Table~\ref{tab:tls} should be read as a case study.

\section{Conclusions}\label{sec:end}

We have proposed three tests that recognize a known structure in a model that does not declare it, each followed by a change of formulation made before the model is handed to the solver. In separable quadratic facility location we eliminate the allocations within groups and write at most one cone for each group. In bin packing we drop the constraints that only break the symmetry and build an arc-flow network. In trim loss we recover the products hidden in the cones and linearize them. In all three cases a solution in the original variables is recovered at the end.

Our experiments show what one gains when a test succeeds. In facility location the largest gains are on KG, and they are gains in computing time, since the original formulation also ends very close to the optimal value. On other families the loss in the relaxation can be substantial, and with side constraints the gain shrinks as the number of groups per customer grows. A dedicated code remains the natural choice when the input is known to be a plain facility location problem. In bin packing there is much to gain from a network within our size limits, even over the original model with a good warm-start solution. In trim loss the first step should be to expose the products, and whether to go on to linearize them depends on the solver.

The three tests differ in what they accept besides the structure itself. In location, side constraints are kept, at the price discussed above. In trim loss all other linear constraints are kept too, provided that they do not involve the variables $r_h$. In bin packing only symmetry-breaking constraints are accepted, and any other constraint makes the test abstain.

The tests are sufficient conditions, and they are specific. None of the three recognized a formulation in the \scanCount{} linear instances of the \href{https://miplib.zib.de/}{MIPLIB 2017 Collection} \citep{GleixnerEtAl21}. The two conic tests have little opportunity there, and the bin packing test declines large models (more than 300,000 rows and columns in total, or more than two million nonzeros), so that it examined \scanTried{} instances and not the other \scanSkipped{}. On these \scanTried{} instances the median time of the whole scan was \scanMedianTried{} milliseconds, but the maximum was \scanMax{} seconds. In a solver, an inexpensive screen on the constraint types and dimensions should therefore precede any costly normalization. We also tried the two conic tests on CBLIB \citep{Friberg16}. Of its \cblibFiles{} files, \cblibMixed{} have integer variables, and \cblibTested{} of these contain only cones of dimension three, the only ones our two tests can accept. The tests recognized the six trim loss instances of Section~\ref{sec:tls} and nothing else. Eight more files contain separable quadratic facility location in a perspective formulation, with each cone written on a scaled copy of the opening variable. After the scan we therefore added the substitution of copies described in Section~\ref{sec:fl}, and with it the location test recognizes these eight files and no others. The extended results give the details. We have no evidence of an overall speedup on general MIPs.

\section*{Software and data}
The programs are part of \sieve{}, version 1.1.1, at \url{https://github.com/mfischetti-arch/MIP-Sieve} and on Zenodo (\href{https://doi.org/10.5281/zenodo.25716122}{doi:10.5281/zenodo.25716122}). The same archive contains the lists of inputs, the records of all the runs and a report with extended results. One command rebuilds the tables of the paper from the records, without a solver. It does not repeat the optimization runs. Repeating the Gurobi and Xpress experiments requires commercial solver licenses. The benchmark files belong to their authors, and a script downloads them. The original Benders code is not ours to distribute, and the archive contains only its results on our inputs. The technical report~\citep{SievePreprint} and version 1.0.0 of the software (\href{https://doi.org/10.5281/zenodo.25386285}{doi:10.5281/zenodo.25386285}) document the earlier experiments.

\section*{Declaration on the use of generative AI}
The author used OpenAI Codex, Anthropic Claude and Google Gemini in the course of this research. Their contributions included suggesting preprocessing techniques, searching the literature, developing and testing code, running and analysing computational experiments, checking mathematical arguments, and drafting and revising the manuscript. The author also used the CG-Lateral skill~\citep{FischettiCGLateral26} and found it useful for exploring alternative ideas when the search tended to return to the same approach. The author takes full responsibility for the content of the paper.

\bibliographystyle{plainnat}
\bibliography{refs}

\appendix
\section{Location: numerical tests and further results}\label{app:loc}

\paragraph{Loss in the continuous relaxation.}
We prove the statements of Section~\ref{sec:fl} on the relaxations. We call the original formulation the linked one. For the $k$-th group, fix $0\le y_i\le1$ and $u_k$ satisfying~\eqref{eq:domain}, and let $q=\max\{0,u_k-\sum_{i\in Z_k}y_i\}$. We claim that the minimum group costs in \nolinks{} and \proj{} coincide, that for $q=0$ they coincide with the linked cost as well, and that for $q>0$ the linked cost has the same value if and only if
\begin{equation}\label{eq:loss}
        q\,b_k\le c_{ij} s_k \quad\text{for every }i\in P_k\text{ with }y_i>0 .
\end{equation}
Indeed, the free facilities can supply up to $\sum_{i\in Z_k} y_i$. Assign as much as possible to them. If $q=0$, the cost vanishes. Otherwise \eqref{eq:domain} gives $s_k>0$. On the positive-cost facilities with $y_i>0$, minimizing $\sum_i c_{ij} x_{ij}^2/y_i$ at total $q$ yields the unique shares
\[
       x_{ij}=\frac{q\,b_k\,y_i}{c_{ij} s_k}.
\]
The Cauchy--Schwarz argument of Proposition~\ref{p:equal}, with weights $c_{ij}/y_i$, gives the value $b_kq^2/s_k$. It increases with the total charged to those facilities, so using less free service cannot improve it. These shares are at most $q\le1$ and attain the projected value. They satisfy every removed link exactly when~\eqref{eq:loss} holds. If a link fails, strict convexity on the paid shares precludes any other split of equal cost.

For $q>0$ it suffices to check~\eqref{eq:loss} at a cheapest facility in $P_k$ with $y_i>0$. This detects a loss at the given point. It does not specify which links to restore. Once a share is capped, reallocating its excess may violate another link.

For the bound, let $\bar c$ be the largest positive unit cost in the group, so that $\rho=\bar c/b_k$. At any fixed feasible $(u_k,y)$ with $q>0$, denote the minimum linked and projected group costs by $C_L$ and $C_P$, respectively. Then
\[
  1\le \frac{C_L}{C_P}\le \frac{(1+\rho)^2}{4\rho}.
\]
Indeed, put $Y=\sum_{i\in P_k}y_i$. Since $q\le Y$, the shares $x_{ij}=q y_i/Y$ respect all the paid links. Write $A=\sum_{i\in P_k}c_{ij} y_i/Y$ and $B=\sum_{i\in P_k}y_i/(Yc_{ij})$. This split costs $q^2 A/Y$, whereas $C_P=q^2/(YB)$. Hence the ratio is at most $AB$. The elementary Kantorovich inequality follows here by averaging $c_{ij}+b_k\bar c/c_{ij}\le b_k+\bar c$ with weights $y_i/Y$. Thus $4b_k\bar cAB\le(A+b_k\bar cB)^2\le(b_k+\bar c)^2$. For $\rho=1$ nothing is lost, even when the opening variables $y_i$ take fractional values that differ from one another.

For example, set $u_k=1$, $y_1=y_2=1/2$ and $(c_{1j},c_{2j})=(1,9)$. The links force a half to each facility at cost 5. Both \nolinks{} and \proj{} assign nine tenths to the cheaper one at cost 1.8. The ratio $5/1.8$ attains the bound. More generally, the same values $y_1=y_2=1/2$ with costs $b_k,\bar c$ give equality for every $\rho$. Equal values for \nolinks{} and \proj{} imply no equality of bounds at the end of root processing.

\paragraph{Machines and times.}
The Gurobi, Xpress and HiGHS experiments ran on exclusively allocated Intel Xeon E3-1220 v2 blades at 3.10 GHz, with single-thread workers pinned to cores. SCIP required a different processor for the conic runs, and we paired the methods on a pinned core of a shared AVX2 node. The recorded times include recognition, construction, solution, recovery and checking. For runs with charged times $t_1,\dots,t_k$ we report $T=\exp\big(\frac1k\sum_i\log(1+t_i)\big)-1$. For Xpress and SCIP on KG the time of Native starts with the model ready to solve, that of \proj{} includes construction, and neither includes recognition. Two sets of runs were added after the main campaign, on the same blades and with the same scheme: the aggressive presolve on the additional panel of bin packing, and \code{Direct} with Xpress on trim loss. In both cases we repeated a control of the main campaign. The original assignment on the additional panel gave 150 closures and $T=27.04$, against 150 and 27.12 in the main campaign, and \code{Transport} with Xpress gave 12 closures and $T=24.65$, against 12 and 24.21. Xpress solves \code{Direct} with its general routine \code{XPRSoptimize}, since its MIP routine does not accept nonconvex quadratic constraints.

\paragraph{Acceptance.}
The verifier checks variable bounds, integrality, and the linear and quadratic constraints of the input model with tolerance $10^{-5}$. Let $p$ be the cost checked in the input model, $d$ the reported dual bound and $p_\star$ the smallest verified cost available for the same input. In addition to optimal status, feasibility and the time test, we require
\[
 \frac{|p-d|}{\max\{10^{-10},|p|\}}\le10^{-4},\qquad
 d\le p_\star+10^{-4}\max\{1,|p_\star|\}.
\]
The first check matters for \nolinks{}. With $y_i=0$, a violation of $10^{-6}$ in $x_{ij}^2\le y_iz_{ij}$ can allow $x_{ij}=10^{-3}$, which the original link would detect. When the returned allocation of a whole-model instance fails the input check, \nolinks{} can recompute it at the rounded values of the opening variables. We accept the repair only if it passes the checks with the recovered cost, and we never change the dual bound. On KG, status, feasibility after possible repair and time alone would give \kgLoose{} closures for \nolinks{}. The bound tests reduce them to \kgDrop{}, and \kgStrict{} remain without repairs. On the other families the three counts are \ufLoose{}, \ufDrop{} and \ufStrict{}. The count of \proj{} never changes.

\paragraph{Bounds in the projected model.}
When all customers are fully projected we impose $\sum_iy_i\ge1$. If the $k$-th group, of customer $j$, has positive costs, we use
\[
 s_k\le\sum_{i\in P_k}\frac{b_k}{c_{ij}},\qquad t_k\le\max_{i\in P_k}\frac{c_{ij}}{b_k}.
\]
For a full customer without zero costs we also use $s_k\ge\min_{i\in P_k}b_k/c_{ij}$ and $t_k\ge1/\sum_{i\in P_k}(b_k/c_{ij})$. The upper bound on $s_k$ follows from $y_i\le1$. For the one on $t_k$, note that the least $r_k$ in the model satisfies $r_k\le1$ and $r_k\le\sum_{i\in P_k}y_i$, whereas $s_k\ge(\min_{i\in P_k}b_k/c_{ij})\sum_{i\in P_k}y_i$. Hence $t_k=r_k^2/s_k$ satisfies the bound, and for $s_k=0$ we have $r_k=0$ and take $t_k=0$. The lower bounds follow from $\sum_iy_i\ge1$ and from the upper bound on $s_k$. All these bounds therefore hold at a least-cost completion of any feasible choice of the opening variables $y_i$ and of the group totals, even for fractional $y_i$, and the value of the relaxation does not change.

\paragraph{Definition of the side constraints.}
For regions, we sort the facilities by opening cost, breaking ties by mean unit cost and then by index, and cut the list into $K$ consecutive blocks of equal size, up to one facility when $K$ does not divide $n$. Each block may serve at most $1.1/K$ of the total demand. For delivery, let $c_{\min}$ and $c_{\max}$ be the smallest and the largest unit cost of the matrix. The band of an allocation is $\tau_{ij}=1+\lfloor K(c_{ij}-c_{\min})/(c_{\max}-c_{\min})\rfloor$, with the value $K+1$ replaced by $K$, and the additional constraint reads $\sum_{i,j}\tau_{ij}x_{ij}\le Lm$. Here $L$ is halfway between the average band in a solution of the model without this constraint and the average band when every customer is served in its lowest band, rounded up to a multiple of $10^{-4}$. The first solution comes from one run of \proj{} with 300 seconds and seed 0, optimal within the tolerance on 47 of the 70 matrices. All the models are feasible by construction, and in none of them does the starting solution already satisfy the additional constraints.

We chose these rules in a pilot on synthetic matrices, before any run with side constraints on the public data. The rule for regions was changed twice, because with the first version the constraint had almost no effect and with the second only one of the $K$ constraints could be active. The first version of the bands, based on ranks, gave a single band on three families where almost all costs are equal. We then fixed the values of $K$, the table and the form of the conclusions.

\begin{table}[tb]\centering
\caption{Side constraints. Distance of the final bound from the best verified cost (median over all runs, closed or not), median number of nodes, models with an active additional constraint in the best solution, and median cost increase due to the additional constraints. Active means equality within a relative tolerance of $10^{-4}$. The increase is computed where the model without the constraints was solved, i.e., on all the KG instances and on \sideUIncrease{} of the other forty.}\label{tab:sidemore}
\footnotesize\tabcolsep=4pt
\begin{tabular}{llrrrrrrrrr}
\toprule
&&&\multicolumn{3}{c}{Distance}&\multicolumn{3}{c}{Nodes}&&\\
\cmidrule(lr){4-6}\cmidrule(lr){7-9}
Costs&Constraint&$K$&Native&\nolinks{}&\proj{}&Native&\nolinks{}&\proj{}&Active&Increase\\\midrule
\SideMore
\bottomrule
\end{tabular}
\end{table}

\paragraph{Results with side constraints.}
On all 260 models the groups found by the test coincide one by one with those computed from the data. The three methods run one after the other on the same core, in an order that rotates. Here $p_\star$ is recomputed with $z=x^2$ from the verified solutions, since the solver accepts small violations of the cones. The recovery recomputes the allocations from the opening variables and the group totals, and the verifier with tolerance $10^{-5}$ decides for all methods. The recovery used elsewhere refuses a violation above $10^{-6}$ and would have refused \sideRefused{} of the closed runs of \proj{}. The intervals in Table~\ref{tab:side} come from 10,000 bootstrap samples of the matrices within each class or family. A run that is not closed counts as 300 seconds, hence the ratio is one of performance within a fixed budget, and it understates the difference in solution time when \proj{} closes a run that the original formulation leaves open at the time limit. Table~\ref{tab:sidemore} gives the final bounds.

We had written down one prediction before the runs. On CLSA\_GapA, Chess and FPP11 the unit costs of a customer are either very small or very large. The bands separate the two kinds of costs, whereas the regions mix them. We therefore expected the fall of the relaxation, above 80\% when we project whole customers, to remain with regions and almost vanish with delivery. With regions it is \sideFallRegLo\% to \sideFallRegHi\% on these families. With delivery it is at most \sideFallDelHi\% on the \sideFallDelNum{} instances out of 15 where both relaxations returned optimal status.

\begin{table}[tb]\centering
\caption{Larger KG matrices and new UflLib instances, with three seeds. $N$, $T$, ratio and interval are as in Table~\ref{tab:side}.}\label{tab:scale}
\footnotesize\tabcolsep=4pt
\begin{tabular}{llrrrrrrrrr}
\toprule
&&&\multicolumn{2}{c}{Native}&\multicolumn{2}{c}{\nolinks{}}&\multicolumn{2}{c}{\proj{}}&\multicolumn{2}{c}{Native/\proj{}}\\
\cmidrule(lr){4-5}\cmidrule(lr){6-7}\cmidrule(lr){8-9}\cmidrule(lr){10-11}
Costs&Constraint&Runs&$N$&$T$&$N$&$T$&$N$&$T$&Ratio&Interval\\\midrule
\ScaleRows
\bottomrule
\end{tabular}
\end{table}

\paragraph{Larger matrices and new instances.}
A last set of runs tests the method beyond the panels above. Before any run we fixed the instances, the models, the analysis and the rule described below. The larger KG matrices are the first instance of each of the six classes of size 500 and of size 750. The new instances are the sixth to the tenth file of the seven families of Section~\ref{sec:fl} that have at least ten. Table~\ref{tab:scale} reports the results. On KG the ratio is a lower estimate, since the original formulation is almost always at the time limit. On the matrices of size 750 without side constraints it finds neither a solution nor a positive bound in \scaleNoRoot{} runs of \scaleNoRootOf{}. With five regions no method closes a KG run. On the new instances all the closures come from two families, BildeKrarup and GalvaoRaggi. In none of the \scalePairs{} pairs of model and seed does \proj{} lose a run that the original formulation closes. These runs use the recovery of the main campaign, which refused one run of \proj{} with optimal status. We count it as not closed.

We also tested a rule for choosing the formulation, fixed on the earlier records alone. It keeps the original formulation when the median over the groups of $(\rho-1)^2/(4\rho)$ exceeds 100. It selects the original formulation on Chess, CLSA\_GapA and FPP11, and changes neither $N$ nor $T$ with respect to always using \proj{}. Only the mean distance of the final bound from the best verified cost improves, from \scaleRuleProjDist\% to \scaleRuleDist\%.

\section{Projection and Benders decomposition}\label{app:benders}

A code designed for quadratic facility location should be expected to beat an automatic change of formulation on that problem. The reference is the method of \citet{FischettiLjubicSinnl17}. We implemented it in Gurobi and also ran the original code, which uses CPLEX.

In both Benders codes the master problem contains the opening variables $y_i$ and a single variable $w$ for the total allocation cost. For customer $j$ and any $\lambda_j\ge0$ the linked perspective cost is at least $\lambda_j-\sum_i h_{ij}(\lambda_j)y_i$, where $h_{ij}(\lambda)=\lambda^2/(4c_{ij})$ if $c_{ij}>0$ and $\lambda\le2c_{ij}$, and $h_{ij}(\lambda)=\lambda-c_{ij}$ otherwise. Summing over the customers gives a valid cut for $w$. It is tight at the point to be separated if each $\lambda_j$ solves $\sum_i y_i\min\{1,\lambda_j/(2c_{ij})\}=1$, where the term is $y_i$ if $c_{ij}=0$, and we take $\lambda_j=0$ if the zero-cost facilities alone have a total opening of at least one. Before branching we run the stabilized loop of the original article (Section~4.2) with at most 2,000 iterations and pass the cuts that are tight at the end to the solver. We then separate the same cuts at the nodes, add a cut on the infeasible integer solutions and round the fractional points. The original code is the version used in the original article. We compiled it without changes with CPLEX 12.7.0 and ran it on one thread with the default options for quadratic costs. It requests a relative gap of $10^{-9}$, against $10^{-4}$ for our two methods in Gurobi, which makes its times conservative.

We used three seeds, 300 seconds per run and the same blades and acceptance test as above. Every method is charged the recognition of the perspective model, the recovery of the allocations and the final checks. For the original code we use the time it reports, which excludes reading the cost file. We fixed the methods, the primary measure and the wording of the possible conclusions before running the KG instances. The primary measure is the geometric mean over the KG instances of the ratio between Benders decomposition and \proj{} in the time to build and solve the model. It is \bdRatio{} for our implementation, with a 95\% bootstrap interval from \bdRatioLo{} to \bdRatioHi{}, and \bdRatioFls{} for the original code, with interval from \bdRatioFlsLo{} to \bdRatioFlsHi{}. We added the run of the original code on the forty other instances after seeing the other results.

\begin{table}[tb]\centering
\caption{Projection and Benders decomposition, one thread. Parentheses give the number of runs per method. Solve is the average time in seconds to build and solve the model. $T$ covers the whole procedure. The gap is the median distance of the final bound from the best verified cost, over the runs not closed. The runs of \proj{} are new and may differ slightly from those in the main text.}\label{tab:benders}
\footnotesize
\begin{tabular}{lrrrrrr}
\toprule
&\multicolumn{3}{c}{KG (90)}&\multicolumn{3}{c}{Other UflLib (120)}\\
\cmidrule(lr){2-4}\cmidrule(lr){5-7}
Method&$N$&Solve&$T$&$N$&$T$&Gap\\\midrule
\BendersRows
\bottomrule
\end{tabular}
\end{table}

On KG all methods close every run (Table~\ref{tab:benders}). In building and solving the model our Benders implementation is about \bdRatioTimes{} times faster than \proj{} in geometric mean, and the original code about \bdRatioFlsTimes{} times. The total times are much closer because most of the work is now in reading the structure and in checking the solution. There is no reason to pay this price when the structure is known in advance. On the other families all methods close the 45 runs of the three easiest ones, and \proj{} closes \bdLostFLS{} more on Uniform. On the remaining open runs no method dominates. The two Benders codes use different solvers of different age, hence the table compares complete codes and does not isolate the effect of the decomposition. It does not include side constraints, for which both Benders codes would have to be extended.

\section{Bin packing: the test and the procedure}\label{app:bpp}

\paragraph{The test.}
Section~\ref{sec:bpp} describes the test, and we add its details here. All variables must be integer with bounds zero and one, apart from the upper bounds fixed to zero, and the common cost of the bins must be a positive integer. Constraints may have reversed signs, but an assignment constraint that is multiplied by another constant or written as an inequality is not recognized.

We now show that formulations L and T of Section~\ref{sec:bpp} do not change the optimal value. Dropping the extra constraints can only add solutions. Conversely, every packing of the plain model can be renumbered, at no greater cost, to satisfy them. Set $y_j=0$ in every bin without items. All bins cost the same, hence we can give the first labels to the used bins, sorted by the smallest index of an item they contain. These indices are distinct, so the $j$th of them, $m_j$ (say), is at least $j$. An item $i$ in bin $j$ thus has $i\ge m_j\ge j$, as T asks. The used bins precede the empty ones, as the ordering constraints require, and the links of L hold because the capacity constraints give $y_j=1$ wherever there is an item.

For general fixings, the same renumbering applies with the two orders found by the test in place of the indices of the bins and of the items. Besides links, orders between two bins and fixed assignments, the test accepts two other ordering rules, which do not occur in our experiments. In the first, the bins are sorted by a total score of their items, with a positive integer score for each item. This rule is accepted only on its own, with no fixings and not together with the second rule. We can always sort the bins in this way, and the empty ones come last. In the second, an item can go into a bin only if a given earlier bin contains an item that precedes it. The same renumbering satisfies this rule, because the smallest index in a bin increases along the used bins.

\paragraph{Packing search.}
A packing whose number of bins equals a lower bound needs no further proof. We compute a bound $B$ as the largest of the total weight divided by $C$, rounded up, and of two bounds that depend on a threshold $h$ running over the distinct weights. For $h\le C/2$, an item heavier than $C-h$ leaves no room for an item of weight $h$ or more, so we can count its weight as $C$ provided that we also count as zero every weight below $h$. The second bound counts the items of weight at least $h$, of which no bin takes more than $\lfloor C/h\rfloor$. If $B\le k$ and $n\le512$ we run first fit and best fit by decreasing weight, and then a heuristic that fills one bin at a time by solving a subset-sum problem (only when $C\le65{,}536$ and $n^2C\le10^9$). We stop as soon as one of them uses $B$ bins. For plain models with at most 300 items in which $n$ is a multiple of 3 and the total weight is $(n/3)C$, we also list up to 5,000 triples of total weight $C$ and ask a small MIP to partition the items into such triples, with half of the time left and at most six seconds. The warm-start control calls the search with ten seconds and supplies the packing it returns or, failing that, the one of best fit. The arc-flow control skips the search.

\paragraph{Integer counts.}
Let $R$ be a set of choice equalities with unit coefficients on disjoint sets of binary variables, all with the same positive integer right-hand side $d$. An option is defined by the objective coefficient and all entries in the other constraints, and each equality must have the same number $m_o$ of free copies of option $o$. Let $n_o$ count the selected copies of $o$ over all the equalities. The conditions $\sum_o n_o=d\,|R|$ and $0\le n_o\le m_o\,|R|$, with $n_o$ integer, suffice for recovery. List the $n_o$ occurrences of each option consecutively and deal the list cyclically to the equalities. Each equality receives $d$ entries with at most $\lceil n_o/|R|\rceil\le m_o$ copies of option $o$. Costs and the other constraints agree because each occurrence has the same coefficients wherever it is dealt.

\paragraph{Numerical checks.}
We set the relative and absolute gap tolerances to zero. We require feasibility of the recovered packing, optimal status or a valid certificate, $d-p\le10^{-5}$ and $p-d\le10^{-4}$, and we discard any closure with $d>p_\star+10^{-4}$. Five runs of the assignment formulation, on two inputs, claimed optimality for one bin more than a verified packing. We count them as open. The extended results describe the choice of the instances, the limits on the size of the network and the comparison with GCG.

\section{Trim loss: equivalence and the compact model}\label{app:tls}

\paragraph{Cones and linear constraints of the input.}
The files use the Conic Benchmark Format and state the cone of each product as $\|(s-t,2r)\|_2\le s+t$. Squaring, and keeping $s+t\ge0$, we get
\begin{equation}\label{tl:cone}
 r^2\le st,\qquad s,t\ge0 .
\end{equation}
With the menus and the selectors of Section~\ref{sec:tls},
\begin{equation}\label{tl:U}
 s=1+\sum_i\big((1+a_i)^2-1\big)u_i ,
\end{equation}
which equals $(1+x)^2$ because at most one $u_i$ is one. The same holds for $t$, with $b_j$ and $v_j$. The covering constraint of the file is
\begin{equation}\label{tl:row}
 \sum_{h\in H}(r_h-x_h-y_h)\ge d ,
\end{equation}
and becomes~\eqref{tl:prod} when every $r_h$ is private and takes its largest value.

\paragraph{The test.}
We read the six files in rational arithmetic and use neither names nor file metadata. The cones must have the form above, without scaling. Each of $s$ and $t$ must be a variable with its own defining equation of the form~\eqref{tl:U}. The selectors must be general integer variables with explicit nonnegativity constraints, and the at-most-one constraint of a menu must contain exactly its selectors. Each $r_h$ must be continuous and private. Without the terms $r_h-x_h-y_h$ its covering constraint must be empty, and we require $D\ge1$. All other constraints on the selectors are kept. After the solve we compute any other continuous variable from equations of the input, one at a time, given the integer variables and those already recovered. A run in which this fails is not accepted. The verifier requires the integer decisions to be within $10^{-6}$ of integers and checks the original conic input in rational arithmetic. In the direct bilinear run on \code{tls5} with Gurobi and seed 1, an integer variable was returned as 1.0000029944 and the run fails this test. Its rounded solution is feasible.

\paragraph{Equivalence.}
The partial transport model replaces the cones and the covering constraints by~\eqref{tl:tr}, written for every product $h$, and~\eqref{tl:cov}.

\begin{proposition}\label{prop:tls}
Suppose that the two menus of every product satisfy the selector conditions above, and that each $r_h$ is a continuous variable without bounds and with zero cost whose only occurrences are in its cone~\eqref{tl:cone} and in its covering constraint~\eqref{tl:row}. For each $h$, let $s_h$ and $t_h$ be the affine expressions in the selectors given above. If they are variables of the model, either keep their defining equations, bounds, costs and all other occurrences, or substitute the expressions everywhere. Then, for $D\ge1$, an integer choice of $u$ and $v$ is feasible for the conic formulation if and only if it is feasible for the partial transport formulation, and its objective value is the same.
\end{proposition}
\begin{proof}
Let $u$ and $v$ be integer, so that each menu selects at most one option. Assume first that the conic formulation is feasible. Each $r_h$ is at most $(1+x_h)(1+y_h)$ by~\eqref{tl:cone}, and~\eqref{tl:row} then implies~\eqref{tl:prod}. Put $w^h_{ij}=u^h_iv^h_j$. For each product at most one of these values is nonzero, and~\eqref{tl:tr} holds. Product $h$ adds $\min\{D,x_hy_h\}$ to the left-hand side of~\eqref{tl:cov}. The constraint holds if one of these terms is $D$, and otherwise its left-hand side is $\sum_hx_hy_h\ge D$.

Assume now that the partial transport formulation is feasible. By~\eqref{tl:tr}, $w^h_{ij}$ is zero unless $u^h_i=v^h_j=1$, and at most one in that case. As $D\ge1$, the coefficients in~\eqref{tl:cov} are positive. Product $h$ therefore adds at most $\min\{D,x_hy_h\}\le x_hy_h$, and~\eqref{tl:prod} follows. Set $r_h=(1+x_h)(1+y_h)$. Then~\eqref{tl:cone} holds with equality, and each term of~\eqref{tl:row} is $1+x_hy_h$, so that the constraint holds by the definition of $D$. In both directions no variable with a nonzero cost is modified.
\end{proof}

\paragraph{The compact linearization.}
A smaller linear model has one continuous variable $z_i$ for each option of the shorter menu. Consider one product and exchange its two factors, if necessary, so that $|I|\le|J|$. Let $M_i=\min\{\max_{j\in J}b_j,D/a_i\}$ and $M=\max_{i\in I}M_i$. In~\eqref{tl:cov} the product now contributes $\sum_{i\in I}a_iz_i$, subject to
\[
\begin{aligned}
 0\le z_i &\le M_i u_i \quad (i\in I),\qquad
 \sum_{i\in I}z_i \le \sum_{j\in J}\min\{M,b_j\}\,v_j,\\
 z_i &\le \sum_{j\in J}\min\{M_i,b_j\}\,v_j \quad (i\in I:\ M_i<M).
\end{aligned}
\]
If $i$ and $j$ are the selected options, only $z_i$ can be positive, and its largest feasible value is $\min\{M_i,b_j\}$. The largest contribution is then $a_i\min\{M_i,b_j\}=\min\{D,a_ib_j\}$, the transport coefficient. Hence the two models are equivalent for integer $u$ and $v$. The extended results show that the LP bound of the transport model is never worse, and that it can be strictly better.

\end{document}

%% file: results.tex
\newcommand{\LocationRows}{
KG (90) & 40 & 220.60 & 62 & 172.52 & 90 & 7.05 \\
Other UflLib (120) & 44 & 129.68 & 42 & 142.66 & 50 & 56.85 \\
MINLPLib, perspective (42) & 42 & 1.11 & 42 & 1.27 & 42 & 0.19 \\
MINLPLib, quadratic (42) & 42 & 1.50 & -- & -- & 42 & 0.11 \\
}

\newcommand{\PackRows}{
Assignment & 149 & 38.34 & 150 & 27.12 \\
Aggressive presolve & 150 & 37.53 & 146 & 27.81 \\
Warm start & 164 & 19.51 & 168 & 12.63 \\
Arc-flow & 211 & 5.52 & 201 & 3.60 \\
Full procedure & 214 & 4.67 & 208 & 3.18 \\
}
\newcommand{\TrimRows}{
Gurobi & 6 & 62.96 & 11 & 19.47 & 9 & 45.74 & 12 & 16.46 \\
Xpress & 6 & 57.85 & 12 & 10.03 & 6 & 51.42 & 12 & 24.21 \\
SCIP & 6 & 75.31 & 9 & 49.87 & 6 & 62.25 & 12 & 38.75 \\
HiGHS & -- & -- & -- & -- & 8 & 53.09 & 12 & 24.46 \\
}
\newcommand{\PortRows}{
Gurobi & 40 & 220.60 & 90 & 7.05 \\
Xpress & 23 & 274.88 & 90 & 3.99 \\
SCIP & 0 & 300.00 & 90 & 66.37 \\
}

\newcommand{\kgBase}{40}

\newcommand{\kgDrop}{62}
\newcommand{\kgDropTime}{172.52}

\newcommand{\kgProjTime}{7.05}
\newcommand{\ufBase}{44}

\newcommand{\ufDrop}{42}

\newcommand{\ufProj}{50}

\newcommand{\bpBase}{150}

\newcommand{\bpStart}{168}

\newcommand{\bpArc}{201}

\newcommand{\tlsDir}{11}

\newcommand{\tlsProj}{12}
\newcommand{\tlsProjTime}{16.46}

\newcommand{\kgStrict}{59}
\newcommand{\ufStrict}{36}
\newcommand{\tlsStatus}{12}
\newcommand{\kgLoose}{68}
\newcommand{\ufLoose}{45}

\newcommand{\scanMax}{46.40}
\newcommand{\scanCount}{1065}

\newcommand{\bpWin}{41}
\newcommand{\bpLoss}{1}
\newcommand{\bpVectors}{12}
\newcommand{\afWin}{10}
\newcommand{\afLoss}{3}

\newcommand{\arcWon}{36}
\newcommand{\arcLost}{3}

\newcommand{\builtCases}{156}

\newcommand{\builtWarm}{122}

\newcommand{\kgRecognition}{2.703}
\newcommand{\kgRecovery}{2.673}
\newcommand{\kgComplete}{21}
\newcommand{\kgIncomplete}{9}

\newcommand{\fallUniform}{10.23}

\newcommand{\builtNative}{105}
\newcommand{\gcgAll}{53}
\newcommand{\gcgStatic}{58}
\newcommand{\gcgBig}{14}
\newcommand{\gcgFallback}{6}
\newcommand{\gcgFail}{4}

\newcommand{\BendersRows}{
\proj{} & 90 & 1.48 & 6.85 & 49 & 57.11 & 4.07\% \\
Benders & 90 & 0.13 & 5.52 & 45 & 54.00 & 7.10\% \\
Original code & 90 & 0.37 & 5.79 & 45 & 53.71 & 4.33\% \\
}

\newcommand{\bdRatio}{0.08}
\newcommand{\bdRatioLo}{0.07}
\newcommand{\bdRatioHi}{0.09}
\newcommand{\bdRatioTimes}{13}
\newcommand{\bdRatioFls}{0.25}
\newcommand{\bdRatioFlsLo}{0.22}
\newcommand{\bdRatioFlsHi}{0.27}
\newcommand{\bdRatioFlsTimes}{4}

\newcommand{\bdLostFLS}{4}

\newcommand{\kgOpen}{50}
\newcommand{\kgOpenMax}{0.042}
\newcommand{\kgOpenMed}{0.0097}
\newcommand{\kgOpenNear}{26}

\newcommand{\kgNativeNodes}{10}
\newcommand{\xpOpen}{67}
\newcommand{\xpNear}{37}
\newcommand{\xpFar}{30}

\newcommand{\fppBase}{1.85\%}
\newcommand{\fppProj}{3.87\%}
\newcommand{\rhoLow}{27,000}
\newcommand{\rhoHigh}{36,000}
\newcommand{\rhoRest}{150}

\newcommand{\optLoose}{28}
\newcommand{\optLooseTime}{112.81}

\newcommand{\optNative}{14}
\newcommand{\optNativeTime}{216.83}
\newcommand{\optConic}{16}
\newcommand{\optProjTime}{7.15}
\newcommand{\optTimes}{16}

\newcommand{\tlsAltTime}{14.59}

\newcommand{\scanTried}{902}
\newcommand{\scanSkipped}{163}

\newcommand{\scanMedianTried}{18.43}
\newcommand{\cblibFiles}{3,346}
\newcommand{\cblibMixed}{2,412}

\newcommand{\cblibTested}{501}

\newcommand{\pscNativeTime}{3.21}

\newcommand{\pscDropTime}{3.34}
\newcommand{\pscProjTime}{0.79}

\newcommand{\sideRTwoNatGap}{0.017\%}

\newcommand{\sideRTwoRatio}{10.7}

\newcommand{\sideRTwoNatLoose}{17}
\newcommand{\sideRTwoProjLoose}{29}

\newcommand{\sideRFiveRatio}{1.53}

\newcommand{\sideRFiveNatLoose}{1}
\newcommand{\sideRFiveProjLoose}{20}

\newcommand{\sideRTenProj}{6}

\newcommand{\sideRTenRatio}{1.01}

\newcommand{\sideBTwoRatio}{10.5}

\newcommand{\sideBFiveRatio}{3.24}

\newcommand{\sideBTenRatio}{1.52}

\newcommand{\sideURFiveNat}{0}

\newcommand{\sideURFiveProj}{45}

\newcommand{\sideURFiveRatio}{2.19}

\newcommand{\sideUBFiveNat}{30}

\newcommand{\sideUBFiveProj}{75}

\newcommand{\sideUBFiveRatio}{5.83}

\newcommand{\SideRows}{
KG & regions & 2 & 9 & 259.89 & 22 & 214.05 & 88 & 23.46 & 10.7 & [8.82, 12.9] \\
KG & regions & 5 & 0 & 300.00 & 0 & 300.00 & 39 & 195.61 & 1.53 & [1.39, 1.70] \\
KG & regions & 10 & 0 & 300.00 & 0 & 300.00 & 6 & 296.41 & 1.01 & [1.00, 1.02] \\
KG & delivery & 2 & 13 & 260.14 & 18 & 244.97 & 90 & 23.77 & 10.5 & [8.56, 12.7] \\
KG & delivery & 5 & 4 & 297.47 & 6 & 295.42 & 60 & 91.17 & 3.24 & [2.64, 3.94] \\
KG & delivery & 10 & 3 & 285.54 & 3 & 280.73 & 44 & 187.21 & 1.52 & [1.35, 1.71] \\
Other UflLib & regions & 5 & 0 & 300.00 & 0 & 300.00 & 45 & 136.39 & 2.19 & [2.07, 2.31] \\
Other UflLib & delivery & 5 & 30 & 180.38 & 30 & 209.65 & 75 & 30.12 & 5.83 & [5.40, 6.24] \\
}
\newcommand{\SideMore}{
KG & regions & 2 & 0.017\% & 0.015\% & 0.008\% & 10 & 16 & 78 & 30/30 & 8.44\% \\
KG & regions & 5 & 0.36\% & 0.088\% & 0.023\% & 11 & 15 & 829 & 20/30 & 13.94\% \\
KG & regions & 10 & 0.92\% & 0.92\% & 0.81\% & 15 & 20 & 435 & 20/30 & 16.19\% \\
KG & delivery & 2 & 0.035\% & 0.033\% & 0.007\% & 10 & 18 & 147 & 30/30 & 8.74\% \\
KG & delivery & 5 & 0.052\% & 0.066\% & 0.009\% & 11 & 14 & 254 & 30/30 & 17.93\% \\
KG & delivery & 10 & 0.066\% & 0.066\% & 0.025\% & 12 & 13 & 364 & 30/30 & 22.38\% \\
Other UflLib & regions & 5 & 14.88\% & 14.45\% & 6.28\% & 43 & 38 & 650 & 33/40 & 109.85\% \\
Other UflLib & delivery & 5 & 0.28\% & 0.33\% & 0.009\% & 38 & 37 & 192 & 39/40 & 27.98\% \\
}

\newcommand{\sideBNatGapMax}{0.066\%}
\newcommand{\sideFallRegLo}{76}
\newcommand{\sideFallRegHi}{81}
\newcommand{\sideFallDelHi}{0.16}
\newcommand{\sideFallDelNum}{9}
\newcommand{\sideUIncrease}{17}

\newcommand{\sideRefused}{3}
\newcommand{\scaleKGRuns}{36}
\newcommand{\scaleKGNat}{4}

\newcommand{\scaleUflRuns}{105}
\newcommand{\scaleUflNat}{0}
\newcommand{\scaleUflProj}{29}
\newcommand{\scalePairs}{318}

\newcommand{\scaleNoRoot}{11}
\newcommand{\scaleNoRootOf}{18}
\newcommand{\scaleRuleProjDist}{14.0}
\newcommand{\scaleRuleDist}{13.0}
\newcommand{\ScaleRows}{
KG, size 500 & none & 18 & 4 & 297.7 & 7 & 231.5 & 18 & 37.4 & 7.78 & [5.02, 10.46] \\
 & two regions & 18 & 0 & 300.0 & 3 & 269.2 & 12 & 162.7 & 1.84 & [1.10, 3.11] \\
 & five regions & 18 & 0 & 300.0 & 0 & 300.0 & 0 & 300.0 & 1.00 & -- \\
KG, size 750 & none & 18 & 0 & 300.0 & 0 & 300.0 & 18 & 72.5 & 4.09 & [2.83, 5.34] \\
 & two regions & 18 & 0 & 300.0 & 0 & 300.0 & 14 & 152.9 & 1.96 & [1.42, 2.53] \\
 & five regions & 18 & 0 & 300.0 & 0 & 300.0 & 0 & 300.0 & 1.00 & -- \\
New UflLib & none & 105 & 30 & 116.8 & 30 & 128.4 & 30 & 81.1 & 1.43 & [1.17, 1.82] \\
 & five regions & 105 & 0 & 300.0 & 0 & 300.0 & 29 & 155.7 & 1.92 & [1.37, 2.79] \\
}